\PassOptionsToPackage{no-math}{fontspec}
\documentclass[10pt,a4paper,twoside]{article}
\usepackage{fontspec}
\usepackage{amsmath,amssymb,amsthm,mathrsfs}
\usepackage{mathptmx}
\usepackage[a4paper,hmargin=27mm,vmargin=28mm,headheight=14pt,
            headsep=22.676bp,footskip=30pt]{geometry}
\usepackage{fancyhdr,indentfirst}
\usepackage[unicode,hidelinks,bookmarksnumbered]{hyperref}
\hypersetup{pdftitle={The Bergman Metric on $B$-regular domains},
            pdfauthor={Bo-Yong Chen and Jun-Xiang Zuo},
            pdfkeywords={B-regular domain, Bergman metric}}

\newif\iforiginalbreaks
\originalbreakstrue
\newcommand{\originalbreak}{\iforiginalbreaks\newpage\fi}
\newcommand{\papertitle}{The Bergman Metric on $B$-regular domains}
\newcommand{\paperauthors}{Bo-Yong Chen and Jun-Xiang Zuo}
\title{\papertitle}
\author{\paperauthors}
\date{}
\renewcommand{\footnoterule}{%
  \kern-5.01pt\hrule width \ifnum\value{page}=1 5pc\else .4\columnwidth\fi
  \kern4.61pt}
\AtBeginDocument{%
  \setlength{\abovedisplayskip}{6pt}%
  \setlength{\belowdisplayskip}{6pt}%
  \setlength{\abovedisplayshortskip}{3pt}%
  \setlength{\belowdisplayshortskip}{4pt}%
}
\numberwithin{equation}{section}

\makeatletter
\renewcommand\section{\@startsection{section}{1}{\z@}
  {12pt}{6pt}{\centering\normalfont\normalsize\bfseries}}
\renewcommand{\@seccntformat}[1]{\csname the#1\endcsname.\hspace{.5em}}
\renewcommand{\@cite}[2]{[{#1\if@tempswa, #2\fi}]}
\AtBeginDocument{\let\@cite@ofmt\@firstofone}
\NewDocumentCommand{\paperref}{om}{%
  \hyperlink{cite.#2}{\begingroup
    \def\hyper@@link[##1]##2##3##4{##4}%
    \IfNoValueTF{#1}{\cite{#2}}{\cite[#1]{#2}}\endgroup}}
\renewenvironment{thebibliography}[1]
 {\section*{References}\addcontentsline{toc}{section}{References}\vspace{3pt}%
  \small
  \setlength{\baselineskip}{11.9pt}\let\peaksbibitem\@lbibitem
  \def\@biblabel##1{}%
  \def\@lbibitem[##1]##2{\peaksbibitem[##1]{##2}\leavevmode[##1]\hspace{.5em}\ignorespaces}%
  \list{\@biblabel{\@arabic\c@enumiv}}%
  {\setlength{\leftmargin}{1.55em}\setlength{\itemindent}{-1.55em}%
   \setlength{\labelwidth}{0pt}\setlength{\labelsep}{0pt}%
   \setlength{\itemsep}{1.5pt}\setlength{\parsep}{0pt}%
   \setlength{\topsep}{4.2pt}\setlength{\partopsep}{0pt}%
   \usecounter{enumiv}\let\p@enumiv\@empty
   \renewcommand{\theenumiv}{\@arabic\c@enumiv}}%
  \sloppy\clubpenalty4000\widowpenalty4000}
 {\endlist}
\makeatother

\newtheoremstyle{peaks}{6pt}{6pt}{\itshape}{}{\normalfont\bfseries}{.}{.55em}{}
\theoremstyle{peaks}
\newtheorem{theorem}{Theorem}[section]

\newtheorem{corollary}[theorem]{Corollary}
\newtheorem{lemma}[theorem]{Lemma}
\renewcommand{\proofname}{Proof}
\renewenvironment{proof}[1][\proofname]
  {\par\pushQED{\qed}\normalfont\topsep6pt\relax
   \trivlist\item[\hskip\labelsep\itshape #1\@.]\ignorespaces}
  {\popQED\endtrivlist\ignorespacesafterend}

\newcommand{\C}{\mathbb C}
\newcommand{\PSH}{\operatorname{PSH}}
\newcommand{\Vol}{\operatorname{Vol}}
\newcommand{\capacity}{\operatorname{Cap}}
\newcommand{\diam}{\operatorname{diam}}
\newcommand{\Rcal}{\mathscr R}
\newcommand{\db}{\bar\partial}
\newcommand{\dV}{\,\mathrm{d}V}
\newcommand{\dmu}{\,\mathrm{d}\mu_w}

\begin{document}
\thispagestyle{plain}
\iforiginalbreaks\enlargethispage{2pt}\fi
\iforiginalbreaks
  \setlength{\abovedisplayskip}{4pt}
  \setlength{\belowdisplayskip}{4pt}
  \setlength{\abovedisplayshortskip}{.525pt}
  \setlength{\belowdisplayshortskip}{4pt}
\fi

\begingroup
  \renewcommand{\thefootnote}{}
  \footnotetext[0]{This work was supported by the National Natural Science Foundation of China (Grant No.~12271101).}
\endgroup
\begingroup
  \centering
  \noindent
  {\Large\bfseries\papertitle\par}
  \vspace{10pt}
  {\large\scshape\paperauthors\par}
\endgroup
\vspace{12pt}
\begingroup
  \small
  \leftskip=1.8615em \rightskip=1.8615em
  \noindent
	  Abstract. Let $\Omega\subset\C^n$ be a $B$-regular domain.
We show that the Bergman metric tends to infinity at the boundary uniformly in all unit directions.\par
  \par
\endgroup

\vspace{-.954pt}
\section{Introduction}\label{sec:introduction}

Let $\Omega$ be a bounded domain in $\C^n$ and let $\delta(z)$ denote the distance from $z$ to $\partial\Omega$.
Denote by $K_\Omega(z,w)$ the Bergman kernel of $\Omega$ and write $K_\Omega(z)=K_\Omega(z,z)$.
Put
\[
 B_\Omega(w;X)=
 \left(\sum_{j,k=1}^n
 \frac{\partial^2\log K_\Omega(w)}
      {\partial w_j\partial\bar w_k}X_j\overline{X_k}\right)^{1/2},
 \qquad X\in\C^n.
\]
For $p\in\partial\Omega$, we call $\rho_p\in\PSH(\Omega)\cap C(\overline\Omega)$ a peak function at $p$ if $\rho_p(p)=0$ and $\rho_p<0$ on $\overline\Omega\setminus\{p\}$.

Suppose that $\Omega$ is pseudoconvex and that $p\in\partial\Omega$ admits a peak function.
Herbort and Chen independently proved (see \paperref{Herbort2000} and \paperref{Chen2002}) that if $\rho_p$ is Hölder continuous at $p$, then
\begin{equation}\label{eq:question}
 \,\lim_{\Omega\ni w\to p}\inf_{X\ne0}\frac{B_\Omega(w;X)}{|X|}=+\infty.
\end{equation}
They further asked whether the Hölder continuity assumption could be dropped.
If every boundary point admits a peak function , namely , $\Omega$ is $B$-regular in the sense of Sibony, and $\Omega$ has $C^2$ boundary, then divergence in each fixed nonzero direction follows from \paperref{DH2000}.
Here we remove the $C^2$ condition on the boundary.

To this end, put
\[
 k_w(z)=\frac{K_\Omega(z,w)}{\sqrt{K_\Omega(w)}},\qquad
 \mathrm{d}\mu_w(z)=|k_w(z)|^2\dV(z),\qquad
 q(w)=\int_\Omega|z-w|^2\dmu(z).
\]
Here $\mathrm{d}V$ is the Euclidean volume element. By assigning zero mass to the boundary, we may regard $\mu_w$ as a probability measure on $\overline\Omega$.

\begin{theorem}\label{thm:main}
Let $\Omega\subset\C^n$ be a bounded $B$-regular domain . Then
\[
 \lim_{w \to \partial\Omega}q(w)=0,\qquad
 \lim_{w \to \partial\Omega}\inf_{X\ne0}\frac{B_\Omega(w;X)}{|X|}=+\infty.
\]
Moreover, for every $p\in\partial\Omega$ and $f\in C(\overline\Omega)$, we have
\[
 \lim_{\Omega\ni w\to p}\int_\Omega f\dmu=f(p).
\]
\end{theorem}
\iforiginalbreaks\vspace{-.475pt}\fi

We first explain why it suffices to estimate $q(w)$. By the reproducing property, $\int_\Omega z\dmu(z)=w$, whence
\begin{equation}\label{eq:moment}
 \,\int_\Omega|z-p|^2\dmu(z)=q(w)+|w-p|^2.
\end{equation}
Also, for $|X|=1$, take $f(z)=\sum_{j=1}^n\overline{X_j}(z_j-w_j)k_w(z)$ in the extremal formula for the Bergman metric.
Since $f(w)=0$, $\partial_X f(w)=\sqrt{K_\Omega(w)}$ and $\|f\|_2^2\le q(w)$, we have
\begin{equation}\label{eq:metric}
 B_\Omega(w;X)\ge\frac{|X|}{\sqrt{q(w)}}\qquad (X\in\C^n).
\end{equation}

By Sibony's characterization of $B$-regular domains \paperref{Sibony1987} (see also \paperref{Blocki1996}), the domain in Theorem~\ref{thm:main} admits a function $\rho\in C(\overline\Omega)$ such that
\begin{equation}\label{eq:rho}
 \rho|_{\partial\Omega}=0,\qquad -1\le\rho<0\ \quad \text{in }\Omega,\qquad
 \rho-c|z|^2\in\PSH(\Omega)\quad(c>0).
\end{equation}
\originalbreak

\normalsize
\setlength{\abovedisplayskip}{6pt}
\setlength{\belowdisplayskip}{6pt}
\setlength{\abovedisplayshortskip}{3pt}
\setlength{\belowdisplayshortskip}{4pt}
\noindent
Conversely, $\rho(z)-c|z-p|^2$ is a peak function at $p$. For any $\rho$ satisfying \eqref{eq:rho}, set
\[
 H(t)=\sup_{\delta(z)\le t}|\rho(z)|,\qquad
 \Rcal(t)=\inf_{0<r<r_0}
 \left\{H(r)+H(t)\log^n\frac{R}{r}\right\},
\]
where $R>e(1+\diam\Omega)$ and $0<r_0<\min\{1,\sup_\Omega\delta\}$ are fixed.

\begin{theorem}\label{thm:rate}
Let $\Omega$ be a bounded domain in $\C^n$ and let $\rho$ satisfy \eqref{eq:rho}. Then there is a constant $C>0$ such that for every $0<t<r_0$,
\begin{equation}\label{eq:rate}
 \,\sup_{\delta(w)\le t}q(w)\le C\Rcal(t).
\end{equation}
\end{theorem}

\begin{corollary}\label{cor:metric}
Under the hypotheses of Theorem~\ref{thm:rate}, for $w$ sufficiently close to the boundary, we have
\[
 B_\Omega(w;X)\ge\frac{C|X|}{\sqrt{\Rcal(\delta(w))}}.
\]
In particular, if $H(t)=O(t^\gamma)$ with $\gamma>0$, then
\[
 B_\Omega(w;X)\ge C_\gamma|X|\,\delta(w)^{-\gamma/2}
 \left(\log\frac R{\delta(w)}\right)^{-n/2}.
\]
\end{corollary}

\begin{proof}[Proof of Theorem~\ref{thm:main} and Corollary~\ref{cor:metric}]
Fixing $r$ and letting $t\to0$, we obtain $\limsup_{t\to0}\Rcal(t)\le H(r)$.
Letting $r\to0$, we see from \eqref{eq:rate} that $q(w)\to0$.
By \eqref{eq:moment}, as $w\to p$, the mass of $\mu_w$ outside any neighborhood of $p$ tends to zero.
Together with \eqref{eq:metric}, this proves Theorem~\ref{thm:main}.
The first inequality in the corollary follows from \eqref{eq:metric} and \eqref{eq:rate}. For the second, it suffices to take $r=t$ in $\Rcal(t)$.
\end{proof}

\section{Two weighted estimates}\label{sec:weights}

In what follows, let $\rho$ satisfy \eqref{eq:rho}.
Since $\rho$ is a negative plurisubharmonic exhaustion function, $\Omega$ is hyperconvex.
By Richberg's approximation theorem (see \paperref{Richberg1968}), we can approximate $\rho-c|z|^2/2$ from above by a smooth plurisubharmonic function with error at most $-\rho/2$. Adding back $c|z|^2/2$, we obtain \mbox{$\widetilde\rho\in C^\infty(\Omega)$} satisfying
\[
 \rho\le\widetilde\rho\le\rho/2,\qquad
 \widetilde\rho-c|z|^2/2\in\PSH(\Omega).
\]
Since $\widetilde H\le H$, in proving \eqref{eq:rate} we may assume that $\rho$ is smooth in $\Omega$.
Put $h=-\rho$ and denote by $P_\Omega$ the orthogonal projection of $L^2(\Omega)$ onto $A^2(\Omega)=\mathscr O(\Omega)\cap L^2(\Omega)$.
The constant implicit in $\lesssim$ is independent of $w$ and of all scale parameters.

\begin{lemma}\label{lem:moment}
For every $w\in\Omega$, we have
\begin{equation}\label{eq:average}
 q(w)\lesssim\int_\Omega h\dmu.
\end{equation}
\end{lemma}

\begin{proof}
By the reproducing property, $P_\Omega(\bar z_jk_w)=\bar w_jk_w$.
Thus $(\bar z_j-\bar w_j)k_w$ is the $L^2$-minimal solution of \mbox{$\db u=k_w\,\mathrm{d}\bar z_j$}.
In particular, $q(w)$ is precisely the sum of the squared norms of these $n$ minimal solutions.\footnote{The idea of studying the kernel measure from this point of view was inspired by the argument concerning the Berezin transform in \paperref[proof of Theorem~0.2]{Tikaradze2020}.}
Put \mbox{$\psi=-\log h$}. By \eqref{eq:rho},
\[
 i\partial\db\psi=\frac{i\partial\db\rho}{h}
 +i\partial\psi\wedge\db\psi
 \ge\frac{c}{h}\,i\partial\db|z|^2+i\partial\psi\wedge\db\psi.
\]
By the $L^2$ estimate in \paperref{DF1983} (see \paperref[proof of Theorem~1.7]{Chen2017}) and minimality,
\[
 q(w)\lesssim\sum_{j=1}^n\int_\Omega
 |\mathrm{d}\bar z_j|_{i\partial\db\psi}^2\dmu
 \le\frac{n}{c}\int_\Omega h\dmu.\qedhere
\]
\end{proof}

\begin{lemma}\label{lem:projection}
If $f\in L^2(\Omega,h^{-1})$, then for every $s>0$ we have
\begin{equation}\label{eq:projection}
 \,\int_{h\le s}|P_\Omega f|^2\dV
 \lesssim s\int_\Omega\frac{|f|^2}{h}\dV.
\end{equation}
\end{lemma}
\originalbreak

\begin{proof}
We use the cut-off method in \paperref[proof of Proposition~2.1]{Chen2017} and the following estimate in \paperref{Berndtsson1997} (see \paperref{Chen2016}).
If $\Psi$ is a positive $C^2$ function, $\omega$ is a continuous positive definite \mbox{$(1,1)$-form} and $-i\partial\db\Psi\ge\Psi\omega$, then the minimal solution of $\db u=v$ in unweighted $L^2$ satisfies
\begin{equation}\label{eq:berndtsson}
 \,\int_\Omega|u|^2\Psi\dV\le\int_\Omega|v|_\omega^2\Psi\dV.
\end{equation}
Here $|\cdot|_\omega$ denotes the pointwise norm.
Take $F=P_\Omega f$ and $G=\chi^2(h/s)F$, where $0\le\chi\le1$ is smooth, equal to one on $[0,1]$ and zero on $[2,\infty)$.
Put
\[
 \Psi=h+s\log(1+h/s),\qquad
 \omega=-\frac{i\partial\db\Psi}{\Psi}.
\]
Clearly, $h\le\Psi\le2h$ and
\[
 -i\partial\db\Psi=
 \left(1+\frac{s}{s+h}\right)i\partial\db\rho
 +\frac{s}{(s+h)^2}\,i\partial h\wedge\db h.
\]
On $s\le h\le2s$, we have $\omega\ge(36s^2)^{-1}i\partial h\wedge\db h$.
Thus $v=\db G=2s^{-1}\chi(h/s)\chi'(h/s)F\,\db h$ has compact support and $|v|_\omega^2\lesssim\chi^2(h/s)|F|^2$.
Applying \eqref{eq:berndtsson} to the minimal solution $u=G-P_\Omega G$, we obtain
\[
 \int_\Omega h|P_\Omega G|^2\dV
 \le2\int_\Omega(|G|^2+|u|^2)\Psi\dV
 \lesssim s\int_\Omega\chi^2(h/s)|F|^2\dV.
\]
On the other hand, by the self-adjointness of $P_\Omega$,
\[
 \int_\Omega\chi^2(h/s)|F|^2\dV
 =\langle F,G\rangle=\langle f,P_\Omega G\rangle
 \le\left(\int_\Omega\frac{|f|^2}{h}\dV\right)^{1/2}
 \left(\int_\Omega h|P_\Omega G|^2\dV\right)^{1/2}.
\]
Combining the last two inequalities gives \eqref{eq:projection}.
\end{proof}

\section{Proof of Theorem~\ref*{thm:rate}}\label{sec:proof}

Let $g_\Omega(\cdot,w)$ denote the pluricomplex Green function with pole at $w$ and put $A_w=\{g_\Omega(\cdot,w)<-1\}$. We shall use two facts about $A_w$.

First, for every $F\in A^2(\Omega)$ we have
\begin{equation}\label{eq:local}
 \frac{|F(w)|^2}{K_\Omega(w)}\lesssim\int_{A_w}|F|^2\dV.
\end{equation}
Indeed, by \paperref{Chen1999}, there exists $F_0\in A^2(\Omega)$ such that $F_0(w)=0$ and $\|F-F_0\|_{L^2(\Omega)}\le C\|F\|_{L^2(A_w)}$.
It suffices to apply the point evaluation estimate to $F-F_0$(
See also \paperref{Herbort1999}).

Second, there exist constants $C,a>0$ such that
\begin{equation}\label{eq:volume}
 \,\Vol(A_w\cap\{h>s\})\le C\exp\left[-a\left(\frac{s}{h(w)}\right)^{1/n}\right],
 \qquad s>0.
\end{equation}
This follows from \paperref[proofs of Lemmas~3.3 and~3.4]{CX2026}.
To see that the relative extremal function used there can be replaced by our $\rho$, take $dd^c=(i/\pi)\partial\db$.
For any plurisubharmonic function $u$ with \mbox{$-1\le u\le0$}, put $v=\max\{\rho/s,u\}$ and $g_j=\max\{g_\Omega(\cdot,w),-j\}$.
Since $v=u$ on $\{h>s\}$ and $-v\le h/s$, Błocki's integral inequality \paperref[Corollary~2.2]{Blocki1993} gives, for $j\ge1$,
\[
 \int_{A_w\cap\{h>s\}}(dd^cu)^n
 \le\int_\Omega(-g_j)^n(dd^cv)^n
 \le\frac{n!}{s}\int_\Omega h\,(dd^cg_j)^n.
\]
Here $(dd^cg_j)^n$ is a probability measure supported on $\{g_\Omega(\cdot,w)=-j\}$.
Since \mbox{$g_\Omega(z,w)\ge\log(|z-w|/R)$}, its support is contained in $\{|z-w|\le Re^{-j}\}$.
Letting $j\to\infty$ and then taking the supremum over $u$, we obtain $\capacity_\Omega(A_w\cap\{h>s\})\le n!h(w)/s$.
The volume-capacity inequality used in the proof of Lemma~3.4 of that paper now gives \eqref{eq:volume}.
\originalbreak

\iforiginalbreaks
  \setlength{\abovedisplayskip}{4pt}
  \setlength{\belowdisplayskip}{4pt}
  \setlength{\abovedisplayshortskip}{2pt}
  \setlength{\belowdisplayshortskip}{3pt}
\fi
\begin{proof}[Proof of Theorem~\ref{thm:rate}]
By Lemma~\ref{lem:moment}, it suffices to estimate the average of $h$ with respect to $\mu_w$. Put
\[
 M(w)=\int_\Omega h\dmu,\qquad F_w=P_\Omega(hk_w).
\]
By the reproducing property, $M(w)=F_w(w)/\sqrt{K_\Omega(w)}$.
Taking $F=F_w$ in \eqref{eq:local} and then applying Lemma~\ref{lem:projection} to the integral over $A_w\cap\{h\le s\}$, we obtain
\begin{equation}\label{eq:split}
 M(w)^2\lesssim\int_{A_w}|F_w|^2\dV
 \lesssim sM(w)+\int_{A_w\cap\{h>s\}}|F_w|^2\dV.
\end{equation}
Fix $0<r<r_0$ and take
\[
 s=H(r)+Ah(w)\log^n\frac Rr,\qquad aA^{1/n}\ge2n+2.
\]
Then $\{h>s\}\subset\{\delta>r\}$ and, by \eqref{eq:volume}, $\Vol(A_w\cap\{h>s\})\lesssim r^{2n+2}$.
Since $h\le1$, \mbox{$\|F_w\|_2^2\le\|hk_w\|_2^2\le M(w)$}.
For $z$ with $h(z)>s$, the submean value inequality on $B(z,r)$ gives
\[
 |F_w(z)|^2\lesssim r^{-2n}M(w).
\]
Thus the last term in \eqref{eq:split} is at most $Cr^2M(w)$.
Take any $\zeta\in\Omega$, any unit vector $\xi\in\C^n$ and any $0<b<\delta(\zeta)$. Applying the submean value inequality to $\rho-c|\cdot|^2$ on the corresponding disc in the complex line, we obtain
\[
 \rho(\zeta)-c|\zeta|^2
 \le \frac{1}{2\pi}\int_0^{2\pi}\rho(\zeta+be^{i\theta}\xi)\,\mathrm{d}\theta
 -c(|\zeta|^2+b^2)\le -c(|\zeta|^2+b^2).
\]
Letting $b\uparrow\delta(\zeta)$ gives $h(\zeta)\ge c\delta(\zeta)^2$. Taking $\delta(\zeta)=r$, we obtain $cr^2\le H(r)\le s$.

Since $M(w)>0$, it follows from \eqref{eq:split} and Lemma~\ref{lem:moment} that
\[
 q(w)\lesssim M(w)\lesssim H(r)+|\rho(w)|\log^n\frac Rr.
\]
Taking the supremum over $w$ with $\delta(w)\le t$ and then the infimum over $0<r<r_0$ gives \eqref{eq:rate}.
\end{proof}

\addvspace{7pt}
\noindent\hspace*{1em}\textbf{Declaration of AI use.}\enspace
The authors used GPT~6.3-Astra to explore approaches to the proofs and to assist with the related calculations.
They reviewed and verified all AI-assisted material included in this paper and take full responsibility for the arguments, conclusions, and academic integrity of the work.

\iforiginalbreaks\enlargethispage{2\baselineskip}\fi
\addvspace{8pt}
\noindent\begin{minipage}{\linewidth}
  \small
  \setlength{\baselineskip}{11.5pt}
  \setlength{\parindent}{1.2em}
  \indent(Bo-Yong Chen) \textsc{School of Mathematical Sciences, Fudan University, Shanghai, 200433, China}\par
  \indent\textit{Email address}: \href{mailto:boychen@fudan.edu.cn}{\texttt{boychen@fudan.edu.cn}}\par
  \medskip
  \indent(Jun-Xiang Zuo) \textsc{School of Mathematical Sciences, Fudan University, Shanghai, 200433, China}\par
  \indent\textit{Email address}: \href{mailto:26110180074@fudan.edu.cn}{\texttt{26110180074@fudan.edu.cn}}\par
\end{minipage}\par
\end{document}